\documentclass[11pt,a4paper]{article}
\usepackage{amssymb}
\usepackage{amsmath}
\usepackage{latexsym}
\usepackage{amsthm}
\usepackage{dsfont}
\usepackage{enumerate}
\usepackage{hyperref}

\newtheorem{thm}{Theorem}
\newtheorem{lem}[thm]{Lemma}

\theoremstyle{definition}

\newcommand\extrafootertext[1]{
    \bgroup
    \renewcommand\thefootnote{\fnsymbol{footnote}}
    \renewcommand\thempfootnote{\fnsymbol{mpfootnote}}
    \footnotetext[0]{#1}
    \egroup
}

\usepackage{xpatch}
\xpatchcmd{\proof}{\itshape}{\normalfont\proofnameformat}{}{}
\newcommand{\proofnameformat}{}

\begin{document}

\renewcommand{\proofnameformat}{\bfseries}

\begin{center}
{\Large\textbf{Poissonian pair correlations of random subsequences of $\{ n \alpha \}$}}

\vspace{10mm}

\textbf{Bence Borda}

\let\thefootnote\relax

\let\thefootnote\relax
\end{center}

\vspace{10mm}

\begin{abstract}
Motivated by the spacings between the energy levels of physical systems, the sequence $n^2 \alpha$ modulo $1$ has been shown to satisfy a certain pseudorandom property at shrinking scales, called Poissonian pair correlations, for almost every $\alpha$ in the sense of Lebesgue measure. While the result has been extended to sequences $a_n \alpha$ with more general polynomials $a_n$ of the variable $n$, very little is known about the case of concrete irrationals such as $\alpha=\sqrt{2}$. In this paper, we prove the existence of an increasing sequence of positive integers $a_n$ with an arbitrary prescribed polynomial growth rate for which $a_n \alpha$ has Poissonian pair correlations for all algebraic irrational $\alpha$. More precisely, we show that if each positive integer is chosen independently at random with suitable probabilities, then the random sequence $a_n$ of the chosen numbers has the desired property with probability 1. We also determine the pair correlation behavior of $a_n \alpha$ when $a_n$ is a random walk on the positive integers. In both random models, we find the sharp threshold for the Diophantine type of the irrational $\alpha$ that ensures Poissonian pair correlations.
\end{abstract}

\section{Introduction}

The pair correlations of a sequence of real numbers describe the distribution of the sequence modulo 1 at shrinking scales. The pair correlation function of a sequence $x_n \in \mathbb{R}$ is defined as
\[ R (s,N) = \frac{1}{N} \left| \left\{ n, m \in [1,N] : n \neq m, \,\, \| x_n-x_m \| \le \frac{s}{N} \right\} \right| , \quad s \ge 0, \,\, N \in \mathbb{N}, \]
where $\| x \| = \min_{n \in \mathbb{Z}} |x-n|$, $x \in \mathbb{R}$, denotes the distance to the nearest integer function. We say that the sequence $x_n$ has Poissonian pair correlations if $\lim_{N \to \infty} R (s,N) = 2s$ for all real $s \ge 0$. A sequence of independent, identically distributed (i.i.d.) random variables, each uniformly distributed in the interval $[0,1]$, has this property with probability 1.

In this paper, we only consider sequences of the form $x_n=a_n \alpha$, where $a_n$ is a strictly increasing sequence of positive integers and $\alpha \in \mathbb{R}$ is irrational. The most classical example, the Kronecker sequence $n \alpha$ does not have Poissonian pair correlations for any irrational $\alpha$. More generally, if $a_n \ll n$, then $a_n \alpha$ does not have Poissonian pair correlations for any irrational $\alpha$, see Lemma \ref{negative_lemma}.

Motivated by a connection to the Berry--Tabor conjecture \cite{BT} on spacings between energy levels of physical systems, the case $a_n=n^2$ and more general polynomials of $n$ have been studied by Rudnick and Sarnak \cite{RS}, Rudnick and Zaharescu \cite{RZ}, Boca and Zaharescu \cite{BZ}, and Heath-Brown \cite{HB}. See also \cite{ALL,BCGW,BW,KW,LS1,LS2} for connections between pair correlations and the additive energy of the sequence $a_n$. The aforementioned papers establish Poissonian pair correlations for a large class of integer sequences $a_n$, but apply only to a.e.\ $\alpha$ in the sense of Lebesgue measure, leaving open the case of concrete irrationals. For example, it is still an open problem whether the sequence $n^2 \sqrt{2}$ has Poissonian pair correlations. The only known result that allows concrete irrationals is due to Hauke \cite{HA}, who constructed strictly increasing integer sequences $a_n$ of growth rate $a_n=o(n \log n)$ such that $a_n \alpha$ has Poissonian pair correlations (in fact, Poissonian correlations of all orders) for all badly approximable irrational $\alpha$, including all quadratic irrationals, but not for a.e.\ $\alpha$.

In particular, not a single polynomially increasing integer sequence $a_n$ is known for which $a_n \alpha$ has Poissonian pair correlations for concrete, say, algebraic irrational $\alpha$. In this paper, we establish the existence of such sequences.

\begin{thm}\label{polynomial_theorem} For any real constants $c>0$ and $d>1$, there exists a strictly increasing sequence of positive integers $a_n$ such that $a_n=c n^d+O(n^{d-1/2} (\log \log n)^{1/2})$ and $a_n \alpha$ has Poissonian pair correlations for all algebraic irrational $\alpha$ and also for a.e.\ $\alpha$.
\end{thm}

While the metric theory concerns a fixed integer sequence $a_n$ and a randomly chosen $\alpha$, in the present paper we fix $\alpha$ and choose the integer sequence $a_n$ randomly. We work with two random models. First, a random subset of $\mathbb{N}$ in which each positive integer is chosen independently, with $a_n$ being the increasing sequence of the chosen numbers. Second, a sum of i.i.d.\ positive integer-valued random variables, that is, a random walk. Our proof of Theorem \ref{polynomial_theorem} uses the probabilistic method: we show that a random sequence $a_n$ chosen according to the first model with suitable parameters satisfies the claim of Theorem \ref{polynomial_theorem} with probability 1. An explicit construction of a polynomially increasing integer sequence $a_n$ for which $a_n \alpha$ has Poissonian pair correlations for all algebraic irrational $\alpha$ remains open.

The pair correlations of $a_n \alpha$ are sensitive to the Diophantine type of the irrational $\alpha$, defined as
\[ \gamma = \sup \left\{ c \in \mathbb{R} : \liminf_{q \to \infty} q^c \| q \alpha \| < \infty \right\} . \]
Note that $1 \le \gamma \le \infty$, and algebraic irrationals and a.e.\ irrational have Diophantine type $\gamma=1$. In Lemma \ref{negative_lemma} below we recall an obvious Diophantine obstruction: if $a_n \ll n^d$ with some constant $d \ge 1$, then $a_n \alpha$ does not have Poissonian pair correlations for any irrational $\alpha$ of Diophantine type $\gamma>d$. The main message of our results is that for a random integer sequence $a_n$ in either random model, roughly speaking, $a_n \alpha$ has Poissonian pair correlations with probability 1 whenever the obvious obstruction of Lemma \ref{negative_lemma} does not apply.

Our first random model constructs a polynomially increasing random sequence $a_n$ by choosing each positive integer independently at random. The same model with different parameters was studied in \cite[Theorems 1.5 and 1.6]{BCGW} in connection to the metric theory of Lebesgue a.e.\ $\alpha$.
\begin{thm}\label{indicators_theorem} Let $\zeta_1, \zeta_2, \ldots$ be a sequence of independent indicator random variables with distribution $\Pr (\zeta_k=1)=p_k$, $\Pr (\zeta_k=0)=1-p_k$. Assume there exist constants $a>0$, $0<\beta<1$ and $k_0 \in \mathbb{N}$ such that $p_k=a k^{\beta-1}$ for all $k \ge k_0$. Let $a_1<a_2<\cdots$ be the random sequence of the chosen numbers, that is, $\{ a_n : n \in \mathbb{N} \} = \{ k \in \mathbb{N} : \zeta_k=1 \}$. Let $\alpha$ be irrational of Diophantine type $\gamma$. Then
\begin{equation}\label{angrowth}
a_n = \left( \frac{\beta n}{a} \right)^{1/\beta} + O \left( n^{1/\beta-1/2} (\log \log n)^{1/2} \right) \quad \textrm{a.s.}
\end{equation}
and the following hold.
\begin{enumerate}[(i)]
\item If $\beta \gamma <1$, then with probability 1, the sequence $a_n \alpha$ has Poissonian pair correlations.

\item If $\beta \gamma >1$, then with probability 1, the sequence $a_n \alpha$ does not have Poissonian pair correlations.
\end{enumerate}
\end{thm}

In the critical case $\beta \gamma=1$, we would need more precise assumptions on the Diophantine approximation properties of $\alpha$ in order to determine the pair correlation behavior of $a_n \alpha$. Indeed, the assumption that $\alpha$ has Diophantine type $\gamma$ equivalently means that $\| q \alpha \| \le q^{-\gamma+\varepsilon}$ has infinitely many solutions $q \in \mathbb{N}$, whereas $\| q \alpha \| \le q^{-\gamma-\varepsilon}$ has finitely many solutions $q \in \mathbb{N}$. In particular, the Diophantine type only defines the behavior of $\| q \alpha \|$ up to a factor of $q^{o(1)}$, which does not suffice in the critical case $\beta \gamma=1$. For the sake of completeness, we prove a general zero-one law that covers all parameter ranges and all reals.
\begin{thm}\label{indicators01law_theorem} Let $\zeta_1, \zeta_2, \ldots$ be a sequence of independent indicator random variables, and let $a_1<a_2<\cdots$ be the random sequence of the chosen numbers, that is, $\{ a_n : n \in \mathbb{N} \} = \{ k \in \mathbb{N} : \zeta_k=1 \}$. For any $\alpha \in \mathbb{R}$, we have $\Pr (a_n \alpha \textrm{ has Possonian pair correlations}) = 0$ or $1$.
\end{thm}

Our second random model is a random walk $S_n=\sum_{i=1}^n X_i$ with i.i.d.\ random variables $X_i$. As finite expected value $\mathbb{E} X_i < \infty$ would lead to a linearly increasing sequence $S_n \ll n$ a.s., we consider random variables $X_i$ with a heavy-tailed distribution.
\begin{thm}\label{randomwalk_theorem} Let $X_1, X_2, \ldots$ be a sequence of i.i.d.\ positive integer-valued random variables, and let $S_n=\sum_{i=1}^n X_i$. Assume there exist a constant $0<\beta \le 1$ and a slowly varying function $L$ such that $\Pr (X_1 \ge k) \sim k^{-\beta} L(k)$ as $k \to \infty$ and $\Pr (X_1=k) \ll k^{-\beta-1+\varepsilon}$ for all $\varepsilon>0$ with an implied constant that depends on $\varepsilon$. Let $\alpha$ be irrational of Diophantine type $\gamma$.
\begin{enumerate}[(i)]
\item If $\beta \gamma<1$, then with probability 1, the sequence $S_n \alpha$ has Poissonian pair correlations.

\item If $\beta \gamma>1$, then with probability 1, the sequence $S_n \alpha$ does not have Poissonian pair correlations.
\end{enumerate}
\end{thm}
Note that $S_n$ is in the domain of attraction of a stable law of stability index $0<\beta \le 1$ and has growth rate $S_n \ll n^{1/\beta+\varepsilon}$ a.s.\ by the strong law of large numbers \cite[p.\ 212]{PE}. In the critical case $\beta \gamma =1$, we would again need more precise assumptions on the Diophantine approximation properties of $\alpha$ and on the growth rate of the slowly varying function $L$ in order to determine the pair correlation behavior of $S_n \alpha$.

The same random walk $S_n \alpha$ modulo 1 was studied in detail in \cite{BB1,BB2,BB3,BB4,NN,WZ}. At a fixed scale (for example, when counting the number of indices $n \in [1,N]$ such that $S_n \alpha$ modulo 1 falls into a fixed interval $I \subseteq [0,1]$), the sequence behaves like independent random variables when $\beta \gamma <2$, but the behavior is markedly different when $\beta \gamma >2$. Theorem \ref{randomwalk_theorem} establishes a similar phase transition for the behavior of $S_n \alpha$ modulo 1 at shrinking scales. See also \cite{TZZ} resp.\ \cite{FGW} for the pair correlations of random walks whose elementary steps have Bernoulli resp.\ absolutely continuous distributions.

For the sake of completeness, we include a general zero-one law for the pair correlations of random walks with arbitrary distributions.
\begin{thm}\label{randomwalk01law_theorem} Let $X_1, X_2, \ldots$ be a sequence of i.i.d.\ real-valued random variables, and let $S_n=\sum_{i=1}^n X_i$. Then $\Pr (S_n \textrm{ has Poissonian pair correlations})=0$ or $1$.
\end{thm}

The main ingredient in the proof of both Theorem \ref{indicators_theorem} and Theorem \ref{randomwalk_theorem} is a variance estimate with power saving for the pair correlation function $R(s,N)$. The Borel--Cantelli lemma then implies almost sure convergence $R(s,N_{\ell}) \to 2s$ along a polynomially increasing sequence $N_{\ell}$, which suffices to establish Poissonian pair correlations by Lemma \ref{subsequence_lemma}.

\section{Preliminaries}

The set of positive integers is denoted by $\mathbb{N}=\{ 1, 2, \ldots \}$. The notation $a_n \ll b_n$ and $a_n=O(b_n)$ mean that there exists a constant $C>0$ such that $|a_n| \le C b_n$ for all $n \in \mathbb{N}$. We write $a_n=o(b_n)$ if $\lim_{n \to \infty} a_n/b_n=0$ and $a_n \sim b_n$ if $\lim_{n \to \infty} a_n/b_n=1$. The same notation is used for functions. A function $L: [1, \infty) \to (0, \infty)$ is called slowly varying if $\lim_{x \to \infty} L(xy)/L(x)=1$ for all real $y>0$. Recall that for any slowly varying function $L$ and any $\varepsilon>0$, we have $x^{-\varepsilon} \ll L(x) \ll x^{\varepsilon}$ with implied constants that depend on $\varepsilon$. The Lebesgue measure is denoted by $\lambda$, the fractional part function by $\{ \cdot \}$, and the indicator of an event or relation $E$ by $\mathds{1}_E$. The expected value and the variance of a random variable $X$ are denoted by $\mathbb{E}(X)$ and $\mathrm{Var}(X)$, respectively. Throughout, $\varepsilon$ denotes an arbitrary small positive constant whose value can change from line to line.

We first observe that changing, deleting or inserting finitely many terms does not change the fact whether a sequence has Poissonian pair correlations. As this fact seems not to be explicitly stated anywhere in the literature, we give a proof for the sake of completeness. This will immediately lead to the zero-one laws stated in Theorems \ref{indicators01law_theorem} and \ref{randomwalk01law_theorem}.
\begin{lem}\label{xnyn_lemma} Assume the sequence $y_n \in \mathbb{R}$ is obtained from a sequence $x_n \in \mathbb{R}$ by changing, deleting or inserting finitely many terms. If $x_n$ has Poissonian pair correlations, then so does $y_n$.
\end{lem}

\begin{proof} As shown in \cite{ALP,GL}, Poissonian pair correlations imply that the sequence $x_n$ is also uniformly distributed modulo 1. That is, for any interval $I \subseteq [0,1]$, we have
\begin{equation}\label{ud}
\lim_{N \to \infty} \frac{1}{N} \left| \left\{ 1 \le n \le N : \{ x_n \} \in I \right\} \right| = \lambda(I).
\end{equation}
Changing, deleting or inserting finitely many terms changes the left-hand side of the previous formula by $O(1/N)$, hence the sequence $y_n$ is also uniformly distributed modulo 1. Let
\[ \begin{split} R_x(s,N) &= \frac{2}{N} \left| \left\{ 1 \le m<n \le N : \| x_n - x_m \| \le \frac{s}{N} \right\} \right| , \\ R_y(s,N) &= \frac{2}{N} \left| \left\{ 1 \le m<n \le N : \| y_n - y_m \| \le \frac{s}{N} \right\} \right| \end{split} \]
denote the pair correlation functions of $x_n$ and $y_n$, respectively.

Assume $y_n$ is obtained by changing finitely many terms of $x_n$. Let $n_0 \in \mathbb{N}$ be such that $x_n=y_n$ for all $n \ge n_0$. As the number of index pairs $1 \le m<n \le n_0$ is $n_0(n_0-1)/2$, we deduce
\[ \begin{split} |R_x(s,N) - R_y(s,N)| &\le \frac{n_0(n_0-1)}{N} + \frac{2}{N} \sum_{m=1}^{n_0} \left| \left\{ n \in [m+1,N] : \| x_n - x_m \| \le \frac{s}{N} \right\} \right| \\ &{\phantom{\le}} + \frac{2}{N} \sum_{m=1}^{n_0} \left| \left\{ n \in [m+1,N] : \| y_n - y_m \| \le \frac{s}{N} \right\} \right| . \end{split} \]
Applying \eqref{ud} to the intervals $[x_m-\varepsilon, x_m+\varepsilon]$ modulo 1 and $[y_m-\varepsilon, y_m+\varepsilon]$ modulo 1, $1 \le m \le n_0$, with any fixed $\varepsilon>0$ shows that each term of the sums in the previous formula is $o(N)$. For any real $s \ge 0$, we thus have $\lim_{N \to \infty} |R_x(s,N)-R_y(s,N)|=0$. Therefore $y_n$ also has Poissonian pair correlations.

Assume now that $y_n$ was obtained by deleting the first term of $x_n$. Then
\[ \begin{split} |R_x(s,N) - R_y(s,N)| &\le \frac{2}{N} \left| \left\{ 2 \le n \le N : \| x_n - x_1 \| \le \frac{s}{N} \right\} \right| \\ &{\phantom{\le}} +\frac{2}{N} \left| \left\{ 1 \le m \le N-1 : \| y_N - y_m \| \le \frac{s}{N} \right\} \right| , \end{split} \]
which again converges to zero by uniform distribution \eqref{ud}. By iterating this, we observe that the sequence obtained from $x_n$ by deleting the first finitely many terms also has Poissonian pair correlations. Deleting $k$ arbitrary terms corresponds to deleting the first $k$ terms, then changing finitely many terms, hence it also leads to a sequence with Poissonian pair correlations. We can similarly prove that inserting finitely many terms into $x_n$ leads to a sequence with Poissonian pair correlations.
\end{proof}

\begin{proof}[Proof of Theorem \ref{indicators01law_theorem}] Fix $k_0 \in \mathbb{N}$. Let $a_1^*<a_2^*< \cdots$ be the random sequence of those chosen numbers that are at least $k_0$, that is, $\{ a_n^* : n \in \mathbb{N} \} = \{ k \in [k_0,\infty) : \zeta_k=1 \}$. Since $a_n^*$ is obtained from $a_n$ by deleting finitely many terms, Lemma \ref{xnyn_lemma} shows that $a_n \alpha$ has Poissonian pair correlations if and only if $a_n^* \alpha$ does. In particular, the probabilistic event that $a_n \alpha$ has Poissonian pair correlations belongs to the tail sigma-algebra generated by $\zeta_k$, $k \ge k_0$. The claim thus follows from Kolmogorov's zero-one law.
\end{proof}

\begin{proof}[Proof of Theorem \ref{randomwalk01law_theorem}] Lemma \ref{xnyn_lemma} shows that the probabilistic event that $S_n$ has Poissonian pair correlations belongs to the tail sigma-algebra generated by $S_n$, $n \ge n_0$, for any given $n_0 \in \mathbb{N}$. The claim thus follows from the Hewitt--Savage zero-one law \cite[p.\ 64]{BR}.
\end{proof}

In order to prove Poissonian pair correlations, it is enough to check the definition along a suitable subsequence and for rational values of $s$.
\begin{lem}\label{subsequence_lemma} Let $x_n \in \mathbb{R}$ be a sequence. Assume there exists a nondecreasing sequence $N_{\ell} \in \mathbb{N}$, $\ell \in \mathbb{N}$, such that $\lim_{\ell \to \infty} N_{\ell+1}/N_{\ell}=1$ and $\lim_{\ell \to \infty} R(s, N_{\ell})=2s$ for all rational $s>0$. Then $x_n$ has Poissonian pair correlations.
\end{lem}

\begin{proof} Fix a real number $s>0$. Let $0<\varepsilon<s$, and let $s^+ \in (s,s+\varepsilon)$ and $s^- \in (s-\varepsilon, s)$ be rational numbers. For all $\ell \ge \ell_0(\varepsilon, s)$ and all $N_{\ell} \le N \le N_{\ell+1}$, we have $s/N \le s^+/N_{\ell+1}$ and $s/N \ge s^- /N_{\ell}$, consequently
\[ \begin{split} R(s,N) &\le \frac{1}{N_{\ell}} \left| \left\{ n, m \in [1,N_{\ell+1}] : n \neq m, \,\, \| x_n - x_m \| \le \frac{s^+}{N_{\ell+1}} \right\} \right| = \frac{N_{\ell+1}}{N_{\ell}} R(s^+, N_{\ell+1}), \\ R(s,N) &\ge \frac{1}{N_{\ell+1}} \left| \left\{ n, m \in [1,N_{\ell}] : n \neq m, \,\, \| x_n - x_m \| \le \frac{s^-}{N_{\ell}} \right\} \right| = \frac{N_{\ell}}{N_{\ell+1}} R(s^-, N_{\ell}) . \end{split} \]
Taking the limit as $\ell \to \infty$ leads to
\[ 2s^- \le \liminf_{N \to \infty} R(s,N) \le \limsup_{N \to \infty} R(s,N) \le 2s^+ . \]
Letting $\varepsilon \to 0$ shows $\lim_{N \to \infty} R(s,N) = 2s$ for all real $s>0$. Finally, $0 \le R(0,N) \le R(s,N)$ for any $s>0$ proves $\lim_{N \to \infty} R(0,N)=0$.
\end{proof}

The sequence $a_n \alpha$ cannot have Poissonian pair correlations if $\alpha$ is too well approximable by rationals. This observation essentially goes back to Rudnick and Sarnak \cite[Remark 1.2]{RS}.
\begin{lem}\label{negative_lemma} Let $a_n$ be a strictly increasing sequence of positive integers such that $a_n \ll n^d$ with a real constant $d \ge 1$, and let $\alpha \in \mathbb{R}$ be such that $\| q \alpha \| \ll q^{-d}$ for infinitely many $q \in \mathbb{N}$. Then $a_n \alpha$ does not have Poissonian pair correlations.
\end{lem}

\begin{proof} Let $A,B>0$ be constants such that $a_n \le An^d$ for all $n \in \mathbb{N}$ and the set $H=\{ q \in \mathbb{N} : \| q \alpha \| \le B q^{-d} \}$ is infinite. Let $N(q)=\lfloor c q \rfloor$, $q \in H$, with $c=(100AB)^{-1/d}$. For any $q \in H$ and $1 \le n \le N(q)$, letting $p_q$ denote the integer closest to $q \alpha$, we thus have
\[ \left| a_n \alpha - a_n \frac{p_q}{q} \right| \le a_{N(q)} \left| \alpha - \frac{p_q}{q} \right| \le A N(q)^d B q^{-d-1} \le \frac{1}{100q} . \]
Therefore
\[ a_n \alpha \in \bigcup_{p \in \mathbb{Z}} \left[ \frac{p}{q}-\frac{1}{100q}, \frac{p}{q} + \frac{1}{100q} \right] , \]
and in particular, $\| a_n \alpha - a_m \alpha \| \not\in (1/(50q), 49/(50q))$ for all $1 \le n, m \le N(q)$. Choosing, say, $s=c/2$ and $s=c/3$, we have $\| a_n \alpha - a_m \alpha \| \le c/(2N(q)) \, \Longleftrightarrow \, \| a_n \alpha - a_m \alpha \| \le c/(3N(q))$ for $1 \le n,m \le N(q)$. In particular, $R(c/2,N)=R(c/3,N)$ for infinitely many $N \in \mathbb{N}$, consequently $\lim_{N \to \infty} R(s,N) \neq 2s$ for either $s=c/2$ or $s=c/3$.
\end{proof}

\section{Random indicators model}

In this section, we assume that the conditions of Theorem \ref{indicators_theorem} hold. Throughout, implied constants depend only on the parameters $a, \beta, k_0$, the irrational $\alpha$, the real $s \ge 0$, an arbitrary small $\varepsilon>0$ and, in the case of almost sure estimates, the point in the probability space.

We start by proving the almost sure asymptotics \eqref{angrowth} and concentration inequalities for $a_n$ with exponential bounds.
\begin{lem}\label{concentration_lemma} Relation \eqref{angrowth} holds. There exists a constant $C>0$ that depends only on the parameters $a, \beta$ and $k_0$ such that for any $n \in \mathbb{N}$ and any real $C \le t \le \sqrt{n}$, we have
\[ \begin{split} \Pr \left( a_n \ge  \left( \frac{\beta n}{a} \right)^{1/\beta} + t n^{1/\beta-1/2} \right) &\le e^{-t^2/C} , \\ \Pr \left( a_n \le \left( \frac{\beta n}{a} \right)^{1/\beta} - t n^{1/\beta-1/2} \right) &\le e^{-t^2/C} . \end{split} \]
\end{lem}

\begin{proof} Recall that $a_n$ is the sequence of the chosen numbers, $\{ a_n : n \in \mathbb{N} \} = \{ k \in \mathbb{N} : \zeta_k=1 \}$. For any given $n, K \in \mathbb{N}$, by construction we thus have
\begin{equation}\label{zetak_an_equivalence}
\sum_{k=1}^K \zeta_k \ge n \, \Longleftrightarrow \, a_n \le K.
\end{equation}
Recall $\Pr (\zeta_k=1)=p_k=ak^{\beta-1}$ for all $k \ge k_0$. In particular,
\[ \sum_{k=1}^K \mathbb{E}(\zeta_k) = \sum_{k=1}^K p_k = \sum_{k=1}^K a k^{\beta-1}+O(1)=\frac{a}{\beta}K^{\beta} +O(1) \]
and
\[ \sum_{k=1}^K \mathrm{Var} (\zeta_k) = \sum_{k=1}^K p_k (1-p_k) = \left( \frac{a}{\beta}+o(1) \right) K^{\beta}. \]
An application of the law of the iterated logarithm for sums of independent, bounded random variables \cite[p.\ 239]{PE} leads to
\[ \sum_{k=1}^K \zeta_k =\frac{a}{\beta} K^{\beta} + O \left( K^{\beta/2} (\log \log K)^{1/2} \right) \quad \textrm{a.s.} \]
In particular, along the random sequence $K=a_n$ we have
\[ n=\sum_{k=1}^{a_n} \zeta_k = \frac{a}{\beta} a_n^{\beta} + O \left( a_n^{\beta/2} (\log \log a_n)^{1/2} \right) \quad \textrm{a.s.} \]
and the desired almost sure asymptotics \eqref{angrowth} follows.

Now fix $n \in \mathbb{N}$. A classical exponential bound for sums of independent indicator random variables \cite[Chapter 1.3]{TV} states that for any real $t \ge 0$,
\begin{equation}\label{exponential1}
\Pr \left( \sum_{k=1}^K \zeta_k - \sum_{k=1}^K p_k \ge t \sqrt{\sum_{k=1}^K p_k} \right) \le \exp \left(- \min \left\{ \frac{t^2}{4}, \frac{t}{2} \sqrt{\sum_{k=1}^K p_k} \right\} \right)
\end{equation}
and
\begin{equation}\label{exponential2}
\Pr \left( \sum_{k=1}^K \zeta_k - \sum_{k=1}^K p_k \le - t \sqrt{\sum_{k=1}^K p_k} \right) \le \exp \left(- \min \left\{ \frac{t^2}{4}, \frac{t}{2} \sqrt{\sum_{k=1}^K p_k} \right\} \right) .
\end{equation}

First, let $K=\lfloor (\beta n/a)^{1/\beta} + t n^{1/\beta-1/2} \rfloor -1$. One readily checks that with a large enough constant $C>0$, for all $C \le t \le \sqrt{n}$, we have $n \le \sum_{k=1}^K p_k - (2t/\sqrt{C}) \sqrt{\sum_{k=1}^K p_k}$. Relation \eqref{zetak_an_equivalence} thus shows the implication
\[ a_n \ge \left( \frac{\beta n}{a} \right)^{1/\beta} + t n^{1/\beta-1/2} >K \, \Longrightarrow \, \sum_{k=1}^K \zeta_k < n \le \sum_{k=1}^K p_k - \frac{2t}{\sqrt{C}} \sqrt{\sum_{k=1}^K p_k} . \]
Since $t^2/C \le (t/\sqrt{C}) \sqrt{\sum_{k=1}^K p_k}$, the exponential bound \eqref{exponential2} implies the desired estimate
\[ \Pr \left( a_n \ge \left( \frac{\beta n}{a} \right)^{1/\beta} + t n^{1/\beta - 1/2} \right) \le \Pr \left( \sum_{k=1}^K \zeta_k - \sum_{k=1}^K p_k < - \frac{2t}{\sqrt{C}} \sqrt{\sum_{k=1}^K p_k} \right) \le e^{-t^2/C} . \]

Next, let $K=\lceil (\beta n/a)^{1/\beta} - t n^{1/\beta-1/2} \rceil$. We can similarly show that by choosing $C>0$ large enough, for all $C \le t \le \sqrt{n}$, we have
\[ a_n \le \left( \frac{\beta n}{a} \right)^{1/\beta} - t n^{1/\beta-1/2} \le K \, \Longrightarrow \, \sum_{k=1}^K \zeta_k \ge n \ge \sum_{k=1}^K p_k + \frac{2t}{\sqrt{C}} \sqrt{\sum_{k=1}^K p_k}. \]
The exponential bound \eqref{exponential1} thus implies the desired estimate
\[ \Pr \left( a_n \le \left( \frac{\beta n}{a} \right)^{1/\beta} - t n^{1/\beta - 1/2} \right) \le \Pr \left( \sum_{k=1}^K \zeta_k - \sum_{k=1}^K p_k \ge \frac{2t}{\sqrt{C}} \sqrt{\sum_{k=1}^K p_k} \right) \le e^{-t^2/C} . \]
\end{proof}

The pair correlation function of the sequence $a_n \alpha$ is
\[ \begin{split} R(s,N) &= \frac{1}{N} \left| \left\{ n,m \in [1,N] : n \neq m, \,\, \| a_n \alpha - a_m \alpha \| \le \frac{s}{N} \right\} \right| \\ &= \frac{2}{N} \sum_{1 \le m<n \le N} \mathds{1}_{\{ \| a_n\alpha - a_m \alpha \| \le s/N \}} \\ &= \frac{2}{N} \sum_{1 \le j<k \le a_N} \mathds{1}_{\{ \| k \alpha - j \alpha \| \le s/N \}} \zeta_j \zeta_k . \end{split} \]
Note that $\zeta_j$ and $\zeta_k$ are independent by assumption, but the number of terms in the sum is also random. After a preparatory lemma, we will estimate the first and second moments of the sum over $1 \le j<k \le K$ with a fixed $K$, then use the concentration inequalities in Lemma \ref{concentration_lemma} to estimate the first and second moments of $R(s,N)$.

\begin{lem}\label{sumpk_lemma} Assume $\beta \gamma<1$. For any positive integers $j<K$, any real $s \ge 0$ and any $\varepsilon>0$, we have
\[ \sum_{k=j+1}^K \mathds{1}_{\{ \| k \alpha - j \alpha \| \le s/N \}} p_k = \frac{2as}{\beta N} (K^{\beta}-j^{\beta}) + O( j^{\beta-1/\gamma+\varepsilon}) . \]
In particular,
\[ \sum_{k=j+1}^K \mathds{1}_{\{ \| k \alpha - j \alpha \| \le s/N \}} p_k \ll N^{-1} K^{\beta} + 1 . \]
\end{lem}

\begin{proof} Let
\[ P=\sum_{k=j+1}^K \mathds{1}_{\{ \| k \alpha - j \alpha \| \le s/N \}} p_k = \sum_{\ell=1}^{K-j} \mathds{1}_{\{ \| \ell \alpha \| \le s/N \}} p_{j+\ell} \]
denote the sum to be estimated. Letting
\[ s_{\ell} = \sum_{i=1}^{\ell} \mathds{1}_{\{ \| i \alpha \| \le s/N \}} = \left| \left\{ 1 \le i \le \ell : \| i \alpha \| \le \frac{s}{N} \right\} \right| , \]
summation by parts leads to
\[ P=\sum_{\ell=1}^{K-j-1} s_{\ell} (p_{j+\ell}-p_{j+\ell+1}) + s_{K-j} p_K . \]
A classical discrepancy estimate for the Kronecker sequence $n \alpha$ with irrational $\alpha$ of Diophantine type $\gamma$ \cite[p.\ 123]{KN} states that
\[ \sup_{I \subseteq [0,1]} \left| |\{ 1 \le i \le \ell : \{ i \alpha \} \in I \}| - \lambda(I) \ell \right| \ll \ell^{1-1/\gamma+\varepsilon}, \]
where the supremum is over all intervals $I \subseteq [0,1]$. In particular, $s_{\ell} = 2s \ell /N + O (\ell^{1-1/\gamma+\varepsilon})$. Reversing the summation by parts thus yields
\begin{equation}\label{Pestimate}
\begin{split} P &= \frac{2s}{N} \sum_{\ell=1}^{K-j-1} \ell (p_{j+\ell}-p_{j+\ell+1}) + \frac{2s}{N} (K-j) p_K  \\ &{\phantom{=}} + O \left( \sum_{\ell=1}^{K-j-1} \ell^{1-1/\gamma+ \varepsilon} |p_{j+\ell} - p_{j+\ell+1}| + (K-j)^{1-1/\gamma+\varepsilon} p_K \right) \\ &= \frac{2s}{N} \sum_{\ell=1}^{K-j} p_{j+\ell} +O \left( \sum_{\ell=1}^{K-j-1} \ell^{1-1/\gamma+ \varepsilon} |p_{j+\ell} - p_{j+\ell+1}| + (K-j)^{1-1/\gamma+\varepsilon} p_K \right) . \end{split}
\end{equation}

If $j+\ell \ge k_0$, then
\[ |p_{j+\ell}-p_{j+\ell+1}| = a \left| (j+\ell)^{\beta-1} - (j+\ell+1)^{\beta-1} \right| \ll (j+\ell)^{\beta-2}. \]
The previous estimate holds also if $j+\ell<k_0$, as in this case the upper bound is $\ll 1$. Therefore the first error term in \eqref{Pestimate} satisfies
\[ \begin{split} \sum_{\ell=1}^{K-j-1} \ell^{1-1/\gamma+\varepsilon} |p_{j+\ell}-p_{j+\ell+1}| &\ll \sum_{\ell=1}^{K-j-1} \ell^{1-1/\gamma+\varepsilon} (j+\ell)^{\beta-2} \\ &\ll \sum_{\ell=1}^j \ell^{1-1/\gamma +\varepsilon} j^{\beta-2} + \sum_{\ell=j+1}^{\infty} \ell^{1-1/\gamma+\varepsilon} \ell^{\beta-2} \\ &\ll j^{\beta-1/\gamma+\varepsilon} . \end{split} \]
The second error term in \eqref{Pestimate} also satisfies
\[ (K-j)^{1-1/\gamma+\varepsilon} p_K \ll \frac{(K-j)^{1-1/\gamma+\varepsilon}}{K^{1-1/\gamma+\varepsilon}} K^{\beta-1/\gamma+\varepsilon} \ll j^{\beta-1/\gamma+\varepsilon} . \]
If $j \ge k_0$, then the main term in \eqref{Pestimate} is
\[ \sum_{\ell=1}^{K-j} p_{j+\ell} = \sum_{k=j+1}^K a k^{\beta-1} = \int_j^K ax^{\beta-1} \, \mathrm{d} x +O(j^{\beta-1}) = \frac{a}{\beta} ( K^{\beta} - j^{\beta}) + O(j^{\beta-1}) . \]
The previous estimate holds also if $j<k_0$, as in this case the error term is $O(1)$. Substituting the previous three estimates in \eqref{Pestimate} and observing $N^{-1} j^{\beta-1} \ll j^{\beta-1/\gamma+\varepsilon}$ proves the desired relation
\[ P = \frac{2as}{\beta N} (K^{\beta}-j^{\beta}) + O( j^{\beta-1/\gamma+\varepsilon}) . \]
The assumption $\beta \gamma <1$ ensures that $j^{\beta-1/\gamma+\varepsilon} \ll 1$, which shows $P \ll N^{-1} K^{\beta} +1$.
\end{proof}

\begin{lem}\label{K_lemma} Assume $\beta \gamma <1$. For any $N,K \in \mathbb{N}$, any real $s \ge 0$ and any $\varepsilon>0$, we have
\[ \mathbb{E} \left( \sum_{1 \le j<k \le K} \mathds{1}_{\{ \| k \alpha - j \alpha \| \le s/N \}} \zeta_j \zeta_k \right) = \frac{a^2 s K^{2\beta}}{\beta^2 N} +O(N^{-1} K^{\beta} + K^{2\beta-1/\gamma+\varepsilon} +1) \]
and
\[ \mathrm{Var} \left( \sum_{1 \le j<k \le K} \mathds{1}_{\{ \| k \alpha - j \alpha \| \le s/N \}} \zeta_j \zeta_k \right) \ll K^{\beta} (N^{-1} K^{\beta}+1)^2 .  \]
\end{lem}

\begin{proof} For the sake of readability, set
\[ U = \mathbb{E} \left( \sum_{1 \le j<k \le K} \mathds{1}_{\{ \| k \alpha - j \alpha \| \le s/N \}} \zeta_j \zeta_k \right) . \]
Using the fact that $\zeta_j$ and $\zeta_k$ are independent, we deduce
\[ U = \sum_{1 \le j<k \le K} \mathds{1}_{\{ \| k \alpha - j \alpha \| \le s/N \}} p_j p_k  = \sum_{j=1}^{K-1} p_j \sum_{k=j+1}^K \mathds{1}_{\{ \| k \alpha - j \alpha \| \le s/N \}} p_k . \]
An application of Lemma \ref{sumpk_lemma} leads to the desired relation
\[ \begin{split} U &= \sum_{j=1}^{K-1} p_j \frac{2as}{\beta N} (K^{\beta} - j^{\beta}) + O \left( \sum_{j=1}^{K-1} p_j j^{\beta-1/\gamma+\varepsilon} \right) \\ &= \frac{2as}{\beta N} \left( K^{\beta} \sum_{j=1}^{K-1} a j^{\beta-1} - \sum_{j=1}^{K-1} a j^{2\beta-1} +O( K^{\beta}) \right) + O \left( \sum_{j=1}^{K-1} j^{2 \beta -1-1/\gamma+\varepsilon} \right) \\ &= \frac{2as}{\beta N} \left( \frac{a K^{2\beta}}{\beta} - \frac{aK^{2\beta}}{2 \beta} +O(K^{\beta}) \right) +O(K^{2\beta-1/\gamma+\varepsilon}+1) \\ &= \frac{a^2 s K^{2 \beta}}{\beta^2 N} +O(N^{-1} K^{\beta} + K^{2 \beta-1/\gamma+\varepsilon} +1) . \end{split} \]

Consider now the second moment
\[ \begin{split} S &= \mathbb{E} \left( \left( \sum_{1 \le j<k \le K} \mathds{1}_{\{ \| k \alpha - j \alpha \| \le s/N \}}  \zeta_j \zeta_k \right)^2 \right) \\ &= \sum_{\substack{1 \le j_1<k_1 \le K \\ 1 \le j_2 < k_2 \le K}} \mathds{1}_{\{ \| k_1 \alpha - j_1 \alpha \| \le s/N \}} \mathds{1}_{\{ \| k_2 \alpha - j_2 \alpha \| \le s/N \}} \mathbb{E} \left( \zeta_{j_1} \zeta_{k_1} \zeta_{j_2} \zeta_{k_2} \right) . \end{split} \]
Let us partition the index set $J=\{ (j_1, k_1, j_2, k_2) \in [1,K]^4 : j_1 < k_1, \,\, j_2 < k_2 \}$ into the index sets
\[ \begin{split} A&= \{ (j_1, k_1, j_2, k_2) \in J : \{ j_1, k_1 \} \cap \{ j_2, k_2 \} = \emptyset \} , \\ B&= \{ (j_1, k_1, j_2, k_2) \in J : \{ j_1, k_1 \} \cap \{ j_2, k_2 \} = \{ j_1 \}=\{ j_2 \} \}, \\ C&= \{ (j_1, k_1, j_2, k_2) \in J : \{ j_1, k_1 \} \cap \{ j_2, k_2 \} = \{ j_1 \}=\{ k_2 \} \}, \\ D&= \{ (j_1, k_1, j_2, k_2) \in J : \{ j_1, k_1 \} \cap \{ j_2, k_2 \} = \{ k_1 \}=\{ j_2 \} \}, \\ E&= \{ (j_1, k_1, j_2, k_2) \in J : \{ j_1, k_1 \} \cap \{ j_2, k_2 \} = \{ k_1 \}=\{ k_2 \} \}, \\ F&= \{ (j_1, k_1, j_2, k_2) \in J : \{ j_1, k_1 \} = \{ j_2, k_2 \} \}.  \end{split} \]
We thus have $S=S_A+S_B+S_C+S_D+S_E+S_F$ where, for any $T \in \{ A, B, C, D, E, F \}$,
\[ S_T = \sum_{(j_1, k_1, j_2, k_2) \in T} \mathds{1}_{\{ \| k_1 \alpha - j_1 \alpha \| \le s/N \}} \mathds{1}_{\{ \| k_2 \alpha - j_2 \alpha \| \le s/N \}} \mathbb{E} \left( \zeta_{j_1} \zeta_{k_1} \zeta_{j_2} \zeta_{k_2} \right) . \]

For any $(j_1, k_1, j_2, k_2) \in A$, the random variables $\zeta_{j_1}, \zeta_{k_1}, \zeta_{j_2}, \zeta_{k_2}$ are independent, hence $\mathbb{E}(\zeta_{j_1} \zeta_{k_1} \zeta_{j_2} \zeta_{k_2}) = p_{j_1} p_{k_1} p_{j_2} p_{k_2}$. Therefore
\[ \begin{split} S_A &= \sum_{(j_1, k_1, j_2, k_2) \in A} \mathds{1}_{\{ \| k_1 \alpha - j_1 \alpha \| \le s/N \}} \mathds{1}_{\{ \| k_2 \alpha - j_2 \alpha \| \le s/N \}} p_{j_1} p_{k_1} p_{j_2} p_{k_2} \\ &\le \left( \sum_{1 \le j<k \le K} \mathds{1}_{\{ \| k \alpha - j \alpha \| \le s/N \}} p_j p_k \right)^2 = U^2 . \end{split} \]
For any $(j_1, k_1, j_2, k_2) \in B$, we have $j_1=j_2<k_1, k_2$ and $k_1 \neq k_2$, hence
\[ \mathbb{E}(\zeta_{j_1} \zeta_{k_1} \zeta_{j_2} \zeta_{k_2}) = \mathbb{E} (\zeta_{j_1} \zeta_{k_1} \zeta_{k_2}) = p_{j_1} p_{k_1} p_{k_2}. \]
An application of Lemma \ref{sumpk_lemma} leads to
\[ \begin{split} S_B &= \sum_{j_1=1}^{K-1} \sum_{\substack{k_1, k_2 =j+1 \\ k_1 \neq k_2}}^K \mathds{1}_{\{ \| k_1 \alpha - j_1 \alpha \| \le s/N \}} \mathds{1}_{\{ \| k_2 \alpha - j_1 \alpha \| \le s/N \}} p_{j_1} p_{k_1} p_{k_2} \\ &\le \sum_{j_1=1}^{K-1} p_{j_1} \left( \sum_{k=j_1+1}^K \mathds{1}_{\{ \| k \alpha -j_1 \alpha \| \le s/N \}} p_k \right)^2 \ll \sum_{j_1=1}^{K-1}p_{j_1} (N^{-1} K^{\beta}+1)^2 \ll K^{\beta}(N^{-1} K^{\beta}+1)^2 . \end{split} \]
For any $(j_1, k_1, j_2, k_2) \in C$, we have $j_2<j_1=k_2<k_1$, hence
\[ \mathbb{E}(\zeta_{j_1} \zeta_{k_1} \zeta_{j_2} \zeta_{k_2}) = \mathbb{E} (\zeta_{j_1} \zeta_{k_1} \zeta_{j_2}) = p_{j_1} p_{k_1} p_{j_2} . \]
Two applications of Lemma \ref{sumpk_lemma} lead to
\[ \begin{split} S_C &= \sum_{j_2=1}^{K-2} p_{j_2} \sum_{j_1=j_2+1}^{K-1} \mathds{1}_{\{ \| j_1 \alpha - j_2 \alpha \| \le s/N \}} p_{j_1} \sum_{k_1=j_1+1}^K \mathds{1}_{\{ \| k_1 \alpha - j_1 \alpha \| \le s/N \}} p_{k_1} \\ &\ll \sum_{j_2=1}^{K-2} p_{j_2} (N^{-1} K^{\beta} + 1)^2 \ll K^{\beta} (N^{-1} K^{\beta}+1)^2 . \end{split} \]
For any $(j_1, k_1, j_2, k_2) \in D$, we have $j_1<k_1=j_2<k_2$, hence
\[ \mathbb{E}(\zeta_{j_1} \zeta_{k_1} \zeta_{j_2} \zeta_{k_2}) = \mathbb{E} (\zeta_{j_1} \zeta_{k_1} \zeta_{k_2}) = p_{j_1} p_{k_1} p_{k_2} . \]
Two applications of Lemma \ref{sumpk_lemma} lead to
\[ \begin{split} S_D &= \sum_{j_1=1}^{K-2} p_{j_1} \sum_{k_1=j_1+1}^{K-1} \mathds{1}_{\{ \| k_1 \alpha - j_1 \alpha \| \le s/N \}}  p_{k_1} \sum_{k_2=k_1+1}^K \mathds{1}_{\{ \| k_2 \alpha - k_1 \alpha \| \le s/N \}} p_{k_2} \\ &\ll \sum_{j_1=1}^{K-2} p_{j_1} (N^{-1} K^{\beta}+1)^2 \ll K^{\beta} (N^{-1} K^{\beta}+1)^2 . \end{split} \]
For any $(j_1, k_1, j_2, k_2) \in E$, we have $j_1, j_2 < k_1=k_2$ and $j_1 \neq j_2$, hence
\[ \mathbb{E}(\zeta_{j_1} \zeta_{k_1} \zeta_{j_2} \zeta_{k_2}) = \mathbb{E} (\zeta_{j_1} \zeta_{k_1} \zeta_{j_2}) = p_{j_1} p_{k_1} p_{j_2} . \]
As the terms in the sum $S_E$ are symmetric in $j_1, j_2$, we may assume $j_1<j_2$. The triangle inequality for the distance to the nearest integer function $\| x+y \| \le \| x \| + \| y \|$, $x,y \in \mathbb{R}$, shows that
\[ \mathds{1}_{\{ \| k_1 \alpha - j_1 \alpha \| \le s/N \}} \mathds{1}_{\{ \| k_1 \alpha - j_2 \alpha \| \le s/N \}} \le \mathds{1}_{\{ \| j_2 \alpha - j_1 \alpha \| \le 2s/N \}} \mathds{1}_{\{ \| k_1 \alpha - j_2 \alpha \| \le s/N \}} . \]
Two applications of Lemma \ref{sumpk_lemma} lead to
\[ \begin{split} S_E & = 2 \sum_{1 \le j_1 < j_2 < k_1 \le K} \mathds{1}_{\{ \| k_1 \alpha - j_1 \alpha \| \le s/N \}} \mathds{1}_{\{ \| k_1 \alpha - j_2 \alpha \| \le s/N \}} p_{j_1} p_{j_2} p_{k_1} \\ &\le \sum_{j_1=1}^{K-2} p_{j_1} \sum_{j_2=j_1+1}^{K-1} \mathds{1}_{\{ \| j_2 \alpha - j_1 \alpha \| \le 2s/N \}} p_{j_2} \sum_{k_1=j_2+1}^K \mathds{1}_{\{ \| k_1 \alpha - j_2 \alpha \| \le s/N \}} p_{k_1} \\ &\ll \sum_{j_1=1}^{K-2} p_{j_1} (N^{-1} K^{\beta}+1)^2 \ll K^{\beta} (N^{-1}K^{\beta}+1)^2 . \end{split} \]
For any $(j_1, k_1, j_2, k_2) \in F$, we have $j_1=j_2 < k_1 = k_2$, hence
\[ \mathbb{E}(\zeta_{j_1} \zeta_{k_1} \zeta_{j_2} \zeta_{k_2}) = \mathbb{E} (\zeta_{j_1} \zeta_{k_1}) = p_{j_1} p_{k_1} . \]
In particular,
\[ S_F = U \ll N^{-1} K^{2 \beta} + K^{2 \beta-1/\gamma+\varepsilon} +1 \ll K^{\beta} (N^{-1} K^{\beta}+1)^2 . \]
Summing the upper estimates for $S_T$, $T=A,B,C,D,E,F$, leads to
\[ S = S_A+S_B+S_C+S_D+S_E+S_F \le U^2 +O(K^{\beta}(N^{-1}K^{\beta}+1)^2), \]
which establishes the desired upper bound for the variance
\[ \mathrm{Var} \left( \sum_{1 \le j<k \le K} \mathds{1}_{\{ \| k \alpha - j \alpha \| \le s/N \}} \zeta_j \zeta_k \right) = S-U^2 \ll K^{\beta} (N^{-1} K^{\beta}+1)^2 . \]
\end{proof}

\begin{lem}\label{indicators_variance_lemma} Assume $\beta \gamma<1$. For any $N \in \mathbb{N}$, any $s \ge 0$ and any $\varepsilon>0$, we have
\[ \mathbb{E} \left( \left( R(s,N) - 2s \right)^2 \right) \ll N^{-1/2+\varepsilon} + N^{1-1/(\beta \gamma) + \varepsilon} . \]
\end{lem}

\begin{proof} Recall
\[ R(s,N) = \frac{2}{N} \sum_{1 \le j<k \le a_N} \mathds{1}_{\{ \| k \alpha - j \alpha \| \le s/N \}} \zeta_j \zeta_k . \]
Lemma \ref{concentration_lemma} with, say, $t=(\log N)^2$ yields
\begin{equation}\label{aNconcentration}
\Pr ( a_N > K_+) \le e^{-(\log N)^2 /C} \quad \textrm{and} \quad \Pr (a_N < K_-) \le e^{-(\log N)^2 /C}
\end{equation}
with $K_{\pm} = (\beta N/a)^{1/\beta} \pm (\log N)^2 N ^{1/\beta-1/2}$. Using the fact that all terms in the sum are nonnegative and the trivial bounds $0 \le R(s,N) \le N$, we deduce the upper estimates
\begin{equation}\label{RsNupper}
\begin{split} R(s,N) &\le \frac{2}{N} \sum_{1 \le j<k \le K_+} \mathds{1}_{\{ \| k \alpha - j \alpha \| \le s/N \}} \zeta_j \zeta_k + \mathds{1}_{\{ a_N>K_+ \}} N, \\ R(s,N)^2 &\le \left( \frac{2}{N} \sum_{1 \le j<k \le K_+} \mathds{1}_{\{ \| k \alpha - j \alpha \| \le s/N \}} \zeta_j \zeta_k \right)^2 + \mathds{1}_{\{ a_N>K_+ \}} N^2, \end{split}
\end{equation}
and the lower estimates
\begin{equation}\label{RsNlower}
\begin{split} R(s,N) &\ge \frac{2}{N} \sum_{1 \le j<k \le K_-} \mathds{1}_{\{ \| k \alpha - j \alpha \| \le s/N \}} \zeta_j \zeta_k - \mathds{1}_{\{ a_N < K_- \}} \frac{K_-^2}{N}, \\ R(s,N)^2 &\ge \left( \frac{2}{N} \sum_{1 \le j<k \le K_-} \mathds{1}_{\{ \| k \alpha - j \alpha \| \le s/N \}} \zeta_j \zeta_k \right)^2 - \mathds{1}_{\{ a_N < K_- \}} \frac{K_-^4}{N^2} . \end{split}
\end{equation}

Let us estimate the first moment of $R(s,N)$ by taking the expected value of the upper and lower estimates for $R(s,N)$ in \eqref{RsNupper} and \eqref{RsNlower}. Using \eqref{aNconcentration}, the contribution of the indicators is negligible:
\[ \Pr (a_N > K_+) N \ll N^{-100} \quad \textrm{and} \quad \Pr (a_N<K_-) \frac{K_-^2}{N} \ll N^{-100} . \]
Since $K_{\pm} \ll N^{1/\beta}$, Lemma \ref{K_lemma} leads to
\[ \begin{split} \mathbb{E} \left( \frac{2}{N} \sum_{1 \le j<k \le K_{\pm}} \mathds{1}_{\{ \| k \alpha - j \alpha \| \le s/N \}} \zeta_j \zeta_k \right)  &= \frac{2 a^2 s K_{\pm}^{2 \beta}}{\beta^2 N^2} + O(N^{1-1/(\beta \gamma)+\varepsilon} +N^{-1}) \\ &= 2s \left( 1 \pm \left(\frac{a}{\beta}\right)^{1/\beta} (\log N)^2 N^{-1/2} \right)^{2 \beta} \\ &{\phantom{=}}+ O(N^{1-1/(\beta \gamma)+\varepsilon} +N^{-1}) \\ &= 2s + O(N^{-1/2+\varepsilon} + N^{1-1/(\beta \gamma)+\varepsilon}) . \end{split} \]
The previous two formulas thus yield
\begin{equation}\label{ERsN}
\mathbb{E} (R(s,N)) = 2s + O(N^{-1/2+\varepsilon} + N^{1-1/(\beta \gamma)+\varepsilon}) .
\end{equation}

Let us now estimate the second moment of $R(s,N)$ by taking the expected value of the upper and lower estimates for $R(s,N)^2$ in \eqref{RsNupper} and \eqref{RsNlower}. Using \eqref{aNconcentration}, the contribution of the indicators is again negligible:
\[ \Pr (a_N > K_+) N^2 \ll N^{-100} \quad \textrm{and} \quad \Pr (a_N<K_-) \frac{K_-^4}{N^2} \ll N^{-100} . \]
Since $K_{\pm} \ll N^{1/\beta}$, Lemma \ref{K_lemma} leads to
\[ \begin{split} \mathbb{E} \bigg( \bigg( \frac{2}{N} &\sum_{1 \le j<k \le K_{\pm}} \mathds{1}_{\{ \| k \alpha - j \alpha \| \le s/N \}} \zeta_j \zeta_k \bigg)^2 \bigg) \\ &= \left( \mathbb{E} \left( \frac{2}{N} \sum_{1 \le j<k \le K_{\pm}} \mathds{1}_{\{ \| k \alpha - j \alpha \| \le s/N \}} \zeta_j \zeta_k \right) \right)^2 +\mathrm{Var} \left( \frac{2}{N} \sum_{1 \le j<k \le K_{\pm}} \mathds{1}_{\{ \| k \alpha - j \alpha \| \le s/N \}} \zeta_j \zeta_k \right) \\ &= \left( 2s+O(N^{-1/2+\varepsilon} + N^{1-1/(\beta \gamma) + \varepsilon}) \right)^2 +O(N^{-1}) \\ &= 4s^2 + O(N^{-1/2+\varepsilon} + N^{1-1/(\beta \gamma)+\varepsilon}) . \end{split} \]
The previous two formulas thus yield
\[ \mathbb{E} \left( R(s,N)^2 \right) = 4s^2 + O (N^{-1/2+\varepsilon} + N^{1-1/(\beta \gamma)+\varepsilon}) . \]
Together with \eqref{ERsN}, the previous formula implies the desired estimate
\[ \mathbb{E} \left( (R(s,N) - 2s)^2 \right) = \mathbb{E} \left( R(s,N)^2 \right) - 4s \mathbb{E}(R(s,N)) + 4s^2 \ll N^{-1/2+\varepsilon} + N^{1-1/(\beta \gamma) + \varepsilon} . \]
\end{proof}

\begin{proof}[Proof of Theorem \ref{indicators_theorem}] The almost sure asymptotics \eqref{angrowth} was established in Lemma \ref{concentration_lemma}.

(i) Assume $\beta \gamma <1$, and fix a rational $s \ge 0$. By Lemma \ref{indicators_variance_lemma}, we have
\[ \mathbb{E} \left( \left( R(s,N) - 2s \right)^2 \right) \ll N^{-c} \]
with a small constant $c>0$ that depends only on $\beta$ and $\gamma$. Let $N_{\ell} = \lfloor \ell^{2/c} \rfloor$, and note that $\lim_{\ell \to \infty} N_{\ell+1}/N_{\ell}=1$. An application of the Chebyshev inequality yields
\[ \Pr \left( |R(s, N_{\ell}) - 2s| \ge \frac{1}{\log N_{\ell}} \right) \ll \frac{(\log N_{\ell})^2}{N_{\ell}^{c}} \ll \frac{(\log \ell)^2}{\ell^2} . \]
The Borel--Cantelli lemma shows that with probability 1, we have $|R(s, N_{\ell})-2s| < 1/\log N_{\ell}$ for all but finitely many $\ell \in \mathbb{N}$, consequently $\lim_{\ell \to \infty} R(s,N_{\ell}) = 2s$ for all rational $s \ge 0$. By Lemma \ref{subsequence_lemma}, this implies that with probability 1, the sequence $a_n \alpha$ has Poissonian pair correlations.

(ii) Assume $\beta \gamma >1$. The a.s.\ asymptotics \eqref{angrowth} shows in particular that $a_n \ll n^{1/\beta}$ a.s. As $\alpha$ has Diophantine type $\gamma>1/\beta$, the inequality $\| q \alpha \| \ll q^{-1/\beta}$ has infinitely many solutions $q \in \mathbb{N}$. An application of Lemma \ref{negative_lemma} shows that with probability 1, the sequence $a_n \alpha$ does not have Poissonian pair correlations.
\end{proof}

We are finally ready to prove Theorem \ref{polynomial_theorem} using the probabilistic method.

\begin{proof}[Proof of Theorem \ref{polynomial_theorem}] Given constants $c>0$ and $d>1$, let us apply Theorem \ref{indicators_theorem} with $\beta=d^{-1} \in (0,1)$ and $a=d^{-1}c^{-1/d}$ so that asymptotics \eqref{angrowth} is $a_n=cn^d +O(n^{d-1/2} (\log \log n)^{1/2})$ a.s. A classical theorem of Roth states that every algebraic irrational $\alpha$ has Diophantine type $\gamma=1$. Since there are countably many algebraic irrationals, with probability 1, the sequence $a_n \alpha$ has Poissonian pair correlations simultaneously for all algebraic irrational $\alpha$.

As a.e.\ $\alpha$ also has Diophantine type $\gamma=1$, an application of Fubini's theorem shows that with probability 1, the sequence $a_n \alpha$ has Poissonian pair correlations simultaneously for all algebraic irrational $\alpha$ and for a.e. $\alpha$. In particular, the existence of an integer sequence $a_n$ with the desired properties follows.
\end{proof}

\section{Random walk model}

In this section, we assume that the conditions of Theorem \ref{randomwalk_theorem} hold. The assumption $\Pr (X_1 \ge k) \sim k^{-\beta}L(k)$ ensures that $(S_n-b_n)/\sigma_n$ converges to a stable law of stability index $0<\beta \le 1$, where
\[ b_n = \left\{ \begin{array}{ll} 0 & \textrm{if } 0<\beta<1, \\ n \mathbb{E}(X_1 \mathds{1}_{\{ X_1 \le n \}}) & \textrm{if } \beta=1, \end{array} \right. \]
and $\sigma_n L(\sigma_n)^{-1/\beta} \sim n^{1/\beta}$. In particular, $n^{1/\beta-\varepsilon} \ll \sigma_n \ll n^{1/\beta+\varepsilon}$ for all $\varepsilon>0$.

We start with a local large deviation inequality for $S_n$ due to Berger \cite{BE} and Caravenna and Doney \cite{CD}.
\begin{lem}\label{locallargedeviation_lemma} Assume $\beta<1$. For any $n, k \in \mathbb{N}$ and $\varepsilon>0$, we have $\Pr (S_n=k) \ll n k^{-\beta-1+\varepsilon}$ with an implied constant that depends only on the distribution of $X_1$ and $\varepsilon$.
\end{lem}

\begin{proof} The local limit theorem for lattice random variables \cite[p.\ 121]{IL} immediately implies that $\sup_{k \in \mathbb{N}} \Pr (S_n=k) \ll \sigma_n^{-1}$. If $n k^{-\beta}L(k) \ge 1$, then this proves $\Pr (S_n=k) \ll \sigma_n^{-1} \ll n k^{-\beta-1+\varepsilon}$.

Assume now $n k^{-\beta}L(k) < 1$, and let $M_n=\max_{1 \le i \le n} X_i$. An application of the local large deviation inequality \cite[Theorem 1.1]{CD} leads to
\[ \Pr \left( S_n=k, \,\, M_n \le \frac{\beta}{\beta+1} k \right) \ll \frac{1}{\sigma_n} \left( n k^{-\beta}L(k) \right)^{\lceil (\beta+1)/\beta \rceil} \ll n k^{-\beta-1+\varepsilon} . \]
Using the assumption $\Pr (X_1 = k) \ll k^{-\beta-1+\varepsilon}$ and independence, we also deduce
\[ \begin{split} \Pr \left( S_n=k, \,\, M_n > \frac{\beta}{\beta+1} k \right) &\le \sum_{i=1}^n \Pr \left( S_n=k, \,\, X_i > \frac{\beta}{\beta+1} k \right) \\ &\le \sum_{i=1}^n \sum_{\ell>(\beta/(\beta+1))k} \Pr \Bigg( \sum_{\substack{j=1 \\ j \neq i}}^n X_j = k-\ell \Bigg) \Pr (X_i=\ell) \\ &\ll k^{-\beta-1+\varepsilon} \sum_{i=1}^n \sum_{\ell>(\beta/(\beta+1))k} \Pr \Bigg( \sum_{\substack{j=1 \\ j \neq i}}^n X_j = k-\ell \Bigg) \ll n k^{-\beta-1+\varepsilon} . \end{split} \]
Adding the previous two estimates proves the desired relation $\Pr (S_n=k) \ll n k^{-\beta-1+\varepsilon}$.
\end{proof}

The following lemma establishes some basic estimates for the distribution of $S_n \alpha$ modulo $1$.

\begin{lem}\label{weakconvergence_lemma} Assume $\beta<1$. For any $n \in \mathbb{N}$, any interval $I \subseteq [0,1]$ and any $\varepsilon>0$, we have
\begin{equation}\label{weakrate1}
\left| \Pr (\{ S_n \alpha \} \in I) - \lambda(I) \right| \ll n^{-1/(\beta \gamma)+\varepsilon}.
\end{equation}
For any $n \in \mathbb{N}$, $t>0$ and $\varepsilon>0$, we also have
\begin{equation}\label{weakrate2}
\Pr (\| S_n \alpha \| \le t) \ll n t^{(\beta+1)/\gamma-\varepsilon}.
\end{equation}
Both implied constants depend only on the distribution of $X_1$, $\alpha$ and $\varepsilon$.
\end{lem}

\begin{proof} The rate of convergence of the fractional parts $\{ S_n \alpha \}$ to the uniform distribution on the unit interval was found by Berkes and the author. In particular, \cite[Proposition 2.1]{BB1} states that
\begin{equation}\label{kolmogorov}
\sup_{t \in [0,1]} \left| \Pr (\{ S_n \alpha \} \in [0,t]) -t \right| \ll n^{-1/(\beta_0 \gamma_0)}
\end{equation}
under the conditions $\mathbb{E}(X_1^2 \mathds{1}_{\{ |X_1| \le x \}}) \gg x^{2-\beta_0}$ and $\| q \alpha \| \gg q^{-\gamma_0}$. The assumptions of Theorem \ref{randomwalk_theorem} imply these conditions with $\beta_0=\beta+\varepsilon$ and $\gamma_0=\gamma+\varepsilon$, and \eqref{weakrate1} follows.

Let $H=\{ k \in \mathbb{N} : \| k \alpha \| \le t \}$. Since $\alpha$ has Diophantine exponent $\gamma$, we have $k^{-\gamma-\varepsilon} \ll \| k \alpha \| \le t$ and consequently $k \gg t^{-1/\gamma+\varepsilon}$ for all $k \in H$. For any $k, k' \in H$, $k \neq k'$, we similarly have $|k-k'|^{-\gamma-\varepsilon} \ll \| k \alpha - k' \alpha  \| \le 2t$, hence $|k-k'| \gg t^{-1/\gamma+\varepsilon}$. Listing the elements of $H$ in increasing order as $k_1<k_2<\cdots$, we thus have $k_j \gg j t^{-1/\gamma+\varepsilon}$, $j \in \mathbb{N}$. An application of Lemma \ref{locallargedeviation_lemma} leads to \eqref{weakrate2}:
\[ \Pr (\| S_n \alpha \| \le t ) = \sum_{k \in H} \Pr (S_n=k) \ll \sum_{k \in H} n k^{-\beta-1+\varepsilon} \ll \sum_{j=1}^{\infty} n (j t^{-1/\gamma+\varepsilon})^{-\beta-1+\varepsilon} \ll n t^{(\beta+1)/\gamma - \varepsilon}. \]
\end{proof}

We now prove a second moment bound for the pair correlation function of the sequence $S_n \alpha$,
\[ R(s,N) = \frac{1}{N} \left| \left\{ n, m \in [1,N] : n \neq m, \,\, \| S_n \alpha - S_m \alpha \| \le \frac{s}{N} \right\} \right| . \]

\begin{lem}\label{randomwalk_variance_lemma} Assume $\beta \gamma < 1$. For any $N \in \mathbb{N}$ and $s \ge 0$, we have
\[ \mathbb{E} \left( \left( R(s,N) - 2s \right)^2 \right) \ll N^{-c} \]
with a constant $c>0$ that depends only on $\beta$ and $\gamma$. The implied constant depends only on the distribution of $X_1$, $\alpha$ and $s$.
\end{lem}

\begin{proof} The condition $\| S_n \alpha - S_m \alpha \| \le s/N$ is symmetric in $n$ and $m$, so we may assume $m<n$. As the number of pairs $1 \le m<n \le N$ is $N(N-1)/2=N^2/2+O(N)$, we can express $R(s,N)$ in terms of indicators as
\[ R(s,N) -2s = \frac{2}{N} \sum_{1 \le m< n \le N} \left( \mathds{1}_{\{ \| S_n \alpha - S_m \alpha \| \le s/N \}} - \frac{2s}{N} \right) + O (N^{-1}) . \]
It will be enough to prove that the second moment
\[ V= \mathbb{E} \left( \left( \sum_{1 \le m<n \le N} \left( \mathds{1}_{\{ \| S_n \alpha - S_m \alpha \| \le s/N \}} - \frac{2s}{N} \right) \right)^2 \right) \]
satisfies $V \ll N^{2-c}$ with some constant $c>0$.

Expanding the square leads to
\[ V= \sum_{\substack{1 \le m_1 < n_1 \le N \\ 1 \le m_2 < n_2 \le N}} \mathbb{E} \left( \left( \mathds{1}_{\{ \| S_{n_1} \alpha - S_{m_1} \alpha \| \le s/N \}} - \frac{2s}{N} \right) \left( \mathds{1}_{\{ \| S_{n_2} \alpha - S_{m_2} \alpha \| \le s/N \}} - \frac{2s}{N} \right) \right) . \]
Given $1 \le m_1<n_1 \le N$, the interval $[1,N]$ is partitioned into the three intervals $I_1=[1,m_1)$, $I_2=[m_1,n_1)$, $I_3=[n_1,N]$. If $m_2 \in I_i$, then $n_2$ must be in $I_j$ with $j \ge i$. This gives 6 possible cases for the locations of $m_2$ and $n_2$ relative to $m_1$ and $n_1$. Formally, we partition the index set
\[ J= \{ (m_1, n_1, m_2, n_2) \in [1,N]^4 : m_1<n_1, \,\, m_2<n_2 \} \]
into the six index sets
\[ \begin{split} A &= \{ (m_1, n_1, m_2, n_2) \in J : m_1 < n_1 \le m_2 <n_2 \}, \\ B &= \{ (m_1, n_1, m_2, n_2) \in J : m_1 \le m_2 < n_1 \le n_2 \}, \\ C &= \{ (m_1, n_1, m_2, n_2) \in J : m_1 \le m_2 < n_2 < n_1 \}, \\ D &= \{ (m_1, n_1, m_2, n_2) \in J : m_2 < m_1 < n_1 \le n_2 \}, \\ E &= \{ (m_1, n_1, m_2, n_2) \in J : m_2 < m_1 \le n_2 < n_1 \}, \\ F &= \{ (m_1, n_1, m_2, n_2) \in J : m_2 < n_2 < m_1 <n_1 \} . \end{split} \]
For each $T \in \{ A, B, C, D, E, F \}$, let
\[ V_T = \sum_{(m_1, n_1, m_2, n_2) \in T} \mathbb{E} \left( \left( \mathds{1}_{\{ \| S_{n_1} \alpha - S_{m_1} \alpha \| \le s/N \}} - \frac{2s}{N} \right) \left( \mathds{1}_{\{ \| S_{n_2} \alpha - S_{m_2} \alpha \| \le s/N \}} - \frac{2s}{N} \right) \right) . \]
We thus have $V=V_A+V_B+V_C+V_D+V_E+V_F$. We estimate $V_T$ for each $T$ separately. For the sake of readability, let
\[ E(m_1, n_1, m_2, n_2) = \mathbb{E} \left( \left( \mathds{1}_{\{ \| S_{n_1} \alpha - S_{m_1} \alpha \| \le s/N \}} - \frac{2s}{N} \right) \left( \mathds{1}_{\{ \| S_{n_2} \alpha - S_{m_2} \alpha \| \le s/N \}} - \frac{2s}{N} \right) \right). \]
Let $K \in [1,N]$ be a parameter to be chosen.

Consider first $V_A$. For any $(m_1, n_1, m_2, n_2) \in A$, the intervals $(m_1,n_1]$ and $(m_2, n_2]$ are disjoint, therefore $S_{n_1}-S_{m_1}$ is independent of $S_{n_2}-S_{m_2}$. Note also that $S_n-S_m$ has the same distribution as $S_{n-m}$ for any $m<n$. Therefore
\[ E(m_1, n_1, m_2, n_2) = \left( \Pr ( \| S_{n_1-m_1} \alpha \| \le s/N) - \frac{2s}{N} \right) \left( \Pr ( \| S_{n_2-m_2} \alpha \| \le s/N) - \frac{2s}{N} \right) . \]
Let us apply \eqref{weakrate1} if $n-m>K$, and \eqref{weakrate2} if $n-m \le K$ to deduce
\[ \begin{split} \sum_{\substack{(m_1, n_1, m_2, n_2) \in A \\ n_1-m_1>K \\ n_2-m_2>K}} |E(m_1, n_1, m_2, n_2)| &\ll \sum_{\substack{(m_1, n_1, m_2, n_2) \in A \\ n_1-m_1>K \\ n_2-m_2>K}} (n_1-m_1)^{-1/(\beta \gamma)+\varepsilon} (n_2-m_2)^{-1/(\beta \gamma)+\varepsilon} \\ &\ll \sum_{n_1=1}^N \sum_{j>K} j^{-1/(\beta \gamma)+\varepsilon} \sum_{n_2=1}^N \sum_{i>K} i^{-1/(\beta \gamma)+\varepsilon} \\ &\ll N^2 K^{2-2/(\beta \gamma)+\varepsilon} \end{split} \]
and
\[ \begin{split} \sum_{\substack{(m_1, n_1, m_2, n_2) \in A \\ n_1-m_1>K \\ n_2-m_2 \le K}} |E(m_1, n_1, m_2, n_2)| &\ll \sum_{\substack{(m_1, n_1, m_2, n_2) \in A \\ n_1-m_1>K \\ n_2-m_2 \le K}} (n_1-m_1)^{-1/(\beta \gamma)+\varepsilon} \left( K N^{-(\beta+1)/\gamma+\varepsilon} + N^{-1} \right) \\ &\ll \sum_{n_1=1}^N \sum_{j>K} j^{-1/(\beta \gamma)+\varepsilon} \sum_{n_2=1}^N K \left( K N^{-(\beta+1)/\gamma + \varepsilon}+ N^{-1} \right) \\ &\ll N^2 K^{2-1/(\beta \gamma)+\varepsilon} \left( K N^{-(\beta+1)/\gamma+\varepsilon} + N^{-1} \right) . \end{split} \]
The sum of the terms with $n_1-m_1 \le K$ and $n_2-m_2>K$ satisfies the same estimate. Finally,
\[ \begin{split} \sum_{\substack{(m_1, n_1, m_2, n_2) \in A \\ n_1-m_1 \le K \\ n_2-m_2 \le K}} |E(m_1, n_1, m_2, n_2)| &\ll \sum_{\substack{(m_1, n_1, m_2, n_2) \in A \\ n_1-m_1 \le K \\ n_2-m_2 \le K}} \left( K N^{-(\beta+1)/\gamma+\varepsilon} +N^{-1} \right)^2 \\ &\ll N^2 K^2 \left( K N^{-(\beta+1)/\gamma+\varepsilon}+ N^{-1} \right)^2 . \end{split} \]
The previous three formulas, noting that the second one is the geometric mean of the first and third, imply
\begin{equation}\label{VA}
|V_A| \ll N^2 K^{2-2/(\beta\gamma)+\varepsilon} + N^2 K^2 \left( K N^{-(\beta+1)/\gamma+\varepsilon}+N^{-1} \right)^2 .
\end{equation}
By switching the roles of $(m_1, n_1)$ and $(m_2, n_2)$, we can similarly prove that $V_F$ also satisfies the estimate \eqref{VA}.

Consider now $V_B$. For any $(m_1, n_1, m_2, n_2) \in B$, we can write $S_{n_1}-S_{m_1}=X+Y$ and $S_{n_2}-S_{m_2}=Y+Z$ with the independent random variables $X=S_{m_2}-S_{m_1}$, $Y=S_{n_1}-S_{m_2}$ and $Z=S_{n_2}-S_{n_1}$. Assume $m_2-m_1>K$ and $n_2-n_1>K$. Conditioning on $Y$, using independence and applying \eqref{weakrate1}, we deduce
\[ \begin{split} |E(m_1, &n_1, m_2, n_2)| \\ &= \left| \sum_{k=0}^{\infty} \left( \Pr (\| X \alpha+k\alpha\| \le s/N) - \frac{2s}{N} \right) \left( \Pr (\| k \alpha+Z\alpha \| \le s/N) - \frac{2s}{N} \right) \Pr (Y=k) \right| \\ &\le \sup_{x \in \mathbb{R}} \left| \Pr ( \| X \alpha+x \| \le s/N) - \frac{2s}{N} \right| \sup_{y \in \mathbb{R}} \left| \Pr (\| y+Z\alpha \| \le s/N) - \frac{2s}{N} \right| \\ &\ll (m_2-m_1)^{-1/(\beta \gamma)+\varepsilon} (n_2-n_1)^{-1/(\beta\gamma)+\varepsilon} . \end{split} \]
Hence
\begin{equation}\label{VB1}
\begin{split} \sum_{\substack{(m_1, n_1, m_2, n_2) \in B \\ m_2-m_1>K \\ n_2-n_1>K}} |E(m_1, n_1, m_2, n_2)| &\ll \sum_{\substack{(m_1, n_1, m_2, n_2) \in B \\ m_2-m_1>K \\ n_2-n_1>K}} (m_2-m_1)^{-1/(\beta \gamma)+\varepsilon} (n_2-n_1)^{-1/(\beta \gamma)+\varepsilon} \\ &\ll \sum_{n_1=1}^N \sum_{j>K} j^{-1/(\beta \gamma)+\varepsilon} \sum_{m_1=1}^N \sum_{i>K} i^{-1/(\beta \gamma)+\varepsilon} \\ &\ll N^2 K^{2-2/(\beta \gamma)+\varepsilon} . \end{split}
\end{equation}
Assume now $m_2-m_1>K$ and $n_2-n_1 \le K$. Using \eqref{weakrate1} and \eqref{weakrate2}, we similarly deduce
\[ \begin{split} |E(&m_1, n_1, m_2, n_2)| \\ &= \left| \sum_{k=0}^{\infty} \left( \Pr (\| X \alpha+k\alpha \| \le s/N) - \frac{2s}{N} \right) \left( \Pr (\| k\alpha +Z\alpha \| \le s/N) - \frac{2s}{N} \right) \Pr (Y=k) \right| \\ &\le \sup_{x \in \mathbb{R}} \left| \Pr (\| X \alpha+x \| \le s/N) - \frac{2s}{N} \right| \sum_{k=0}^{\infty} \left( \Pr (\| k\alpha+Z\alpha \| \le s/N) + \frac{2s}{N} \right) \Pr (Y=k) \\ &= \sup_{x \in \mathbb{R}} \left| \Pr (\| X \alpha +x \| \le s/N) - \frac{2s}{N} \right| \left( \Pr (\| Y\alpha +Z\alpha \| \le s/N) + \frac{2s}{N} \right) \\ &\ll (m_2-m_1)^{-1/(\beta \gamma)+\varepsilon} \left( (n_2-m_2+1)^{-1/(\beta \gamma) +\varepsilon} +N^{-1} \right) . \end{split} \]
Hence
\begin{equation}\label{VB2}
\begin{split} &\hspace{-10mm} \sum_{\substack{(m_1, n_1, m_2, n_2) \in B \\ m_2-m_1>K \\ n_2-n_1 \le K}} |E(m_1, n_1, m_2, n_2)| \\ &\ll \sum_{m_1=1}^N \sum_{m_2=m_1+K+1}^N (m_2-m_1)^{-1/(\beta \gamma)+\varepsilon} \sum_{n_2=m_2}^N \left( (n_2-m_2+1)^{-1/(\beta \gamma)+\varepsilon} +N^{-1} \right) \sum_{n_1 = n_2 -K}^{n_2} 1 \\ &\ll N K^{2-1/(\beta\gamma)+\varepsilon} . \end{split}
\end{equation}
The case $m_2-m_1 \le K$ and $n_2-n_1>K$ is similar. Assume $m_2-m_1 \le K$, $n_2-n_1 \le K$. Conditioning on $X$ and $Z$ shows
\[ \begin{split} E(m_1, n_1, &m_2, n_2) \\ &= \sum_{k, \ell =0}^{\infty} \mathbb{E} \left( \left( \mathds{1}_{\{ \| k\alpha +Y\alpha \| \le s/N \}} - \frac{2s}{N} \right) \left( \mathds{1}_{\{ \| Y\alpha +\ell \alpha \| \le s/N \}} - \frac{2s}{N} \right) \right) \Pr (X=k) \Pr (Z=\ell) . \end{split} \]
If $\| (k-\ell) \alpha \| > 2s/N$, then $\| k \alpha + Y\alpha \|, \| Y\alpha +\ell \alpha \| \le s/N$ is impossible, therefore
\[ \begin{split} \bigg| \mathbb{E} \bigg( \bigg( \mathds{1}_{\{ \| k\alpha +Y\alpha \| \le s/N \}} - \frac{2s}{N} \bigg) &\bigg( \mathds{1}_{\{ \| Y\alpha +\ell \alpha \| \le s/N \}} - \frac{2s}{N} \bigg) \bigg) \bigg| \\ &\le \frac{2s}{N} (\Pr (\| Y\alpha +k\alpha \| \le s/N)+\Pr (\| Y \alpha +\ell \alpha \| \le s/N))+\frac{4 s^2}{N^2} \\ &\ll N^{-1} (n_1-m_2+1)^{-1/(\beta \gamma)+\varepsilon} + N^{-2} . \end{split} \]
If $\| (k-\ell) \alpha \| \le 2s/N$, then we use the worse bound
\[ \begin{split} \left| \mathbb{E} \left( \left( \mathds{1}_{\{ \| k\alpha +Y\alpha \| \le s/N \}} - \frac{2s}{N} \right) \left( \mathds{1}_{\{ \| Y\alpha +\ell \alpha \| \le s/N \}} - \frac{2s}{N} \right) \right) \right| &\ll \sup_{x \in \mathbb{R}} \Pr (\| Y\alpha +x \| \le s/N) +N^{-1} \\ &\ll (n_1-m_2+1)^{-1/(\beta \gamma)+\varepsilon} +N^{-1} . \end{split} \]
The previous two estimates show
\[ \begin{split} |E(m_1, n_1, &m_2, n_2)| \\ &\ll \left( (n_1-m_2+1)^{-1/(\beta \gamma)+\varepsilon} +N^{-1} \right) \Bigg( N^{-1}+\sum_{\substack{k,\ell=0 \\ \| (k-\ell) \alpha \| \le 2s/N}}^{\infty} \Pr (X=k) \Pr (Z=\ell) \Bigg) . \end{split} \]
An application of \eqref{weakrate1} leads to
\[ \begin{split} \sum_{\substack{k,\ell=0 \\ \| (k-\ell) \alpha \| \le 2s/N}}^{\infty} \Pr (X=k) \Pr (Z=\ell) &= \sum_{\ell=0}^{\infty} \Pr (Z=\ell) \Pr (\| X \alpha - \ell \alpha \| \le 2s/N) \\ &\ll (m_2-m_1+1)^{-1/(\beta \gamma)+\varepsilon} + N^{-1}, \end{split} \]
consequently
\[ |E(m_1, n_1, m_2, n_2)| \ll \left( (n_1-m_2+1)^{-1/(\beta \gamma)+\varepsilon} +N^{-1} \right) \left( (m_2-m_1+1)^{-1/(\beta \gamma)+\varepsilon} + N^{-1} \right) . \]
Hence
\[ \begin{split} \sum_{\substack{(m_1, n_1, m_2, n_2) \in B \\ m_2-m_1 \le K \\ n_2-n_1 \le K}} |E(m_1, n_1, m_2, n_2)| &\ll \sum_{n_1=1}^N \sum_{m_2=1}^{n_1} \left( (n_1-m_2+1)^{-1/(\beta \gamma)+\varepsilon} +N^{-1} \right) \\ &{\phantom{\ll}} \times \sum_{m_1 = m_2-K}^{m_2} \sum_{n_2=n_1}^{n_1+K} \left( (m_2-m_1+1)^{-1/(\beta \gamma)+\varepsilon} + N^{-1} \right) \\ &\ll N K . \end{split} \]
Adding \eqref{VB1}, \eqref{VB2} and the previous formula and noting that $NK^{2-1/(\beta \gamma)+\varepsilon} \ll NK$ leads to
\begin{equation}\label{VB}
|V_B| \ll N^2 K^{2-2/\beta+\varepsilon} + NK .
\end{equation}
By switching the roles of $(m_1, n_1)$ and $(m_2, n_2)$, we can similarly prove that $V_E$ also satisfies the estimate \eqref{VB}.

Finally, consider $V_C$. For any $(m_1, n_1, m_2, n_2) \in C$, we can write $S_{n_1}-S_{m_1}=X+Y$ and $S_{n_2}-S_{m_2}=Y$ with the independent random variables $X=(S_{m_2}-S_{m_1})+(S_{n_1}-S_{n_2})$ and $Y=S_{n_2}-S_{m_2}$. Conditioning on $Y$, using independence, \eqref{weakrate1} and \eqref{weakrate2}, we deduce
\[ \begin{split} |E(m_1, &n_1, m_2, n_2)| \\ &= \left| \sum_{k=1}^{\infty} \left( \Pr (\| X\alpha +k\alpha \| \le s/N) - \frac{2s}{N} \right) \left( \mathds{1}_{\{ \| k \alpha \| \le s/N \}} - \frac{2s}{N} \right) \Pr (Y=k) \right| \\ &\le \sup_{x \in \mathbb{R}} \left| \Pr (\| X\alpha + x \| \le s/N) - \frac{2s}{N} \right| \left( \Pr (\| Y \alpha \| \le s/N) + \frac{2s}{N} \right) \\ &\ll \left( (m_2-m_1)+(n_1-n_2)+1 \right)^{-1/(\beta \gamma)+\varepsilon} \left( (n_2-m_2)^{-1/(\beta \gamma)+\varepsilon} + N^{-1} \right) . \end{split} \]
Hence, treating the cases $\beta \gamma \le 1/2$ and $\beta \gamma >1/2$ separately,
\[ \begin{split} |V_C| &\ll \sum_{n_2=1}^N \sum_{m_2=1}^{n_2-1} \left( (n_2-m_2)^{-1/(\beta \gamma)+\varepsilon}+ N^{-1} \right) \sum_{\substack{i,j = 0 \\ i+j \le N}}^{\infty} (i+j+1)^{-1/(\beta \gamma)+\varepsilon} \\ &\ll N \left( \mathds{1}_{\{ \beta \gamma < 1/2 \}} + \mathds{1}_{\{ \beta \gamma \ge 1/2 \}} N^{2-1/(\beta \gamma)+\varepsilon} \right) . \end{split} \]
Switching the roles of $(m_1, n_1)$ and $(m_2, n_2)$, we can similarly prove that $V_D$ also satisfies the previous estimate. Adding \eqref{VA}, \eqref{VB} and the previous formula thus yields
\[ \begin{split} V &\ll N^2 K^{2-2/(\beta \gamma)+\varepsilon} + N^2 K^2 \left( K N^{-(\beta+1)/\gamma+\varepsilon} + N^{-1} \right)^2 \\ &{\phantom{\ll}} + NK + N \left( \mathds{1}_{\{ \beta \gamma < 1/2 \}} + \mathds{1}_{\{ \beta \gamma \ge 1/2 \}} N^{2-1/(\beta \gamma)+\varepsilon} \right) . \end{split} \]
Choosing $K=N^a$ with a small enough constant $a>0$ proves the desired estimate $V \ll N^{2-c}$ with some constant $c>0$.
\end{proof}

\begin{proof}[Proof of Theorem \ref{randomwalk_theorem}] (i) Using Lemma \ref{randomwalk_variance_lemma}, the proof is identical to the proof of Theorem \ref{indicators_theorem} (i).

(ii) Assume $\beta \gamma >1$. By the strong law of large numbers for sums of i.i.d.\ random variables \cite[p.\ 212]{PE}, we have $S_n \ll n^{1/\beta+\varepsilon}$ a.s.\ with any $\varepsilon>0$. As $\alpha$ has Diophantine type $\gamma>1/\beta$, the inequality $\| q \alpha \| \ll q^{-1/\beta-\varepsilon}$ with a small enough $\varepsilon>0$ has infinitely many solutions $q \in \mathbb{N}$. An application of Lemma \ref{negative_lemma} shows that with probability 1, the sequence $S_n \alpha$ does not have Poissonian pair correlations.
\end{proof}

\vspace{5mm}

\noindent\textsc{Bence Borda}

\noindent\textsc{Department of Mathematics, University of Sussex, Brighton, BN1 9RH, United Kingdom}

\noindent\textsc{Email:} \texttt{b.borda@sussex.ac.uk}
\end{document}